\documentclass[11pt]{article}
\usepackage[a4paper, margin=1in]{geometry}
\usepackage{amsmath,amsthm,amssymb}
\usepackage{graphicx,float,color,fancybox,setspace,hyperref}
\usepackage{pgf,tikz}
\usepackage[affil-it]{authblk}
\usepackage{indentfirst}
\usepackage[section]{placeins}
\usepackage{thmtools}

\hypersetup{
    colorlinks,
    linkcolor={red!60!black},
    citecolor={green!60!black},
    urlcolor={blue!60!black}
}

\usepackage{enumitem}
\usepackage[T1]{fontenc}
\usepackage{lmodern}
\usepackage{microtype}

\newtheorem{theorem}{Theorem}[section]
\newtheorem{lemma}[theorem]{Lemma}

\numberwithin{equation}{section}
\newcommand{\abs}[1]{\lvert #1\rvert}

\setlist[enumerate]{leftmargin = *,itemsep = 3pt,topsep = 4pt}

\begin{document}
\hypersetup{pdftitle={A short proof of the cycle-clique Ramsey conjecture},pdfauthor={}}
\title{A short proof of the cycle--clique Ramsey conjecture}
\author{Yaojun CHEN$^1$, Yanbo ZHANG$^2$, and Yunqing ZHANG$^1$\\
{\small\itshape $^1$School of Mathematics, Nanjing University, Nanjing 210093, China}\\
{\small\itshape $^2$School of Mathematical Sciences, Hebei Normal University, Shijiazhuang 050024, China}}
\date{}
\maketitle

\vspace{-2\baselineskip}

\begin{abstract}
In a 41-page manuscript, OpenAI recently proved the conjecture of Erd\H{o}s, Faudree, Rousseau, and Schelp that $R(C_m,K_n)=(m-1)(n-1)+1$ for $m\ge n\ge3$, except when $m=n=3$.
We give a shorter proof that avoids OpenAI's computer check of $3{,}099$ cases.


\end{abstract}

\section{Introduction}

All graphs are finite and simple.
The Ramsey number $R(C_m,K_n)$ is the least integer $N$ such that every graph on $N$ vertices contains a cycle of length $m$ or an independent set of size $n$.
Such an independent set is a clique of order $n$ in the complement.

The disjoint union of $n-1$ copies of $K_{m-1}$ contains no $C_m$, and an independent set meets each copy in at most one vertex.
This gives the Chv\'atal--Harary lower bound~\cite{ch}
\[
                  R(C_m,K_n)\ge (m-1)(n-1)+1.
\]
When equality holds, the cycle $C_m$ is said to be $K_n$-good.
Bondy and Erd\H{o}s~\cite{be} proved equality for $m\ge n^2-2$.
Faudree and Schelp~\cite{fs} discussed this problem in the proceedings of the 1976 Kalamazoo conference.
In its usual formulation, the conjecture of Erd\H{o}s, Faudree, Rousseau, and Schelp~\cite{efrs} predicts equality down to $m=n$, with one exception $(m,n)=(3,3)$.

Chartrand and Schuster~\cite{cs} proved equality for $n=3$ and $m\ge4$.
Yang, Huang, and Zhang~\cite{yhz} settled the case $n=4$, Bollob\'as et al.~\cite{boll} the case $n=5$, and Schiermeyer~\cite{sch} the case $n=6$.
Cheng, Chen, Zhang, and Ng~\cite{cczn} proved that $R(C_7,K_7)=37$.
Using this value as the base case, Chen, Cheng, and Zhang~\cite{ccz} proved by induction that $R(C_m,K_7)=6m-5$ for every $m\ge7$.

Nikiforov~\cite{nik} proved equality for $m\ge4n+2$.
Keevash, Long, and Skokan~\cite{kls} reduced the condition to $m\ge C\log n/\log\log n$ for an absolute constant $C$.
This left only finitely many pairs in the conjectured range.
OpenAI gave a complete proof in a 41-page manuscript~\cite{openai}.

\begin{theorem}\label{thm:main}
If $m\ge n\ge3$, then
\[
                   R(C_m,K_n)=(m-1)(n-1)+1,
\]
with the sole exception $R(C_3,K_3)=6$.
\end{theorem}

We give a shorter proof of Theorem~\ref{thm:main}.
Write $k=m-1$.
In a minimal counterexample, OpenAI~\cite{openai} finds a clique of order at least $\lfloor k/2\rfloor$ and studies systems of paths joining its vertices.
The proof ends with a computer check of $3{,}099$ cases arising from these systems.

For $k\ge 8$, we improve the clique bound to $\lfloor k/2\rfloor+1$.
The key idea is to choose three pairwise nonadjacent neighbors of a vertex $v$ and form distance layers from these three vertices in $G-v$.
For a clique of order $t>k/2$, we seek $t$ disjoint pairs whose union is independent, since $2t\ge k+1\ge n$.
By shortening a cycle through the clique after adding a path, we can find $k+1$ independent vertices even if some of the pairs must be replaced by singletons.

\section{Finding a large clique}

Write $\abs{G}$, $\alpha(G)$, $\omega(G)$, and $\delta(G)$ for the order, independence number, clique number, and minimum degree of $G$.
For $X\subseteq V(G)$, let $G[X]$ be the subgraph induced by $X$ and let $G-X$ be obtained by deleting $X$.
Write $\alpha(X)$ and $\omega(X)$ for $\alpha(G[X])$ and $\omega(G[X])$.
The closed neighborhood $N_G[X]$ consists of $X$ and all vertices with a neighbor in $X$.
Write $N_G[v]=N_G[\{v\}]$ and $N_G(v)=N_G[v]\setminus\{v\}$.
Path lengths count edges. A graph is $C_m$-free if it contains no copy of $C_m$ as a (not necessarily induced) subgraph.

We use the following values from Table~1 of the survey by Radziszowski~\cite{rad}.
The last value, $R(C_8,K_8)=50$, was obtained independently by Jaradat and Alzaleq~\cite{ja88} and by Zhang and Zhang~\cite{zz}.

\begin{lemma}\label{lem:small}
We have $R(C_3,K_3)=6$ and $R(C_m,K_m)=(m-1)^2+1$ for $4\le m\le8$.
\end{lemma}

Lemma~\ref{lem:small} settles $m=3$.
For $4\le m\le8$, take a $C_m$-free graph on $(m-1)(n-1)+1$ vertices and add $m-n$ disjoint copies of $K_{m-1}$ as new components.
The resulting graph is still $C_m$-free and has $(m-1)^2+1$ vertices.
By Lemma~\ref{lem:small} it has an independent set of size $m$.
At most one vertex comes from each added clique, so at least $n$ belong to the original graph.

We use the next lemma both in the whole graph and within a single layer.

\begin{lemma}\label{lem:expansion}
Let $c>0$ and let $F$ be a graph with $\abs{F}>c\alpha(F)$.
Choose an induced subgraph $H$ of $F$ of minimum order subject to $\abs{H}>c\alpha(H)$.
Then $H$ is connected and $\abs{N_{H}[I]}>c\abs{I}$ for every nonempty independent set $I$ of $H$.
\end{lemma}

\begin{proof}
Both order and independence number add over components, so some component satisfies the same strict inequality.
Minimality gives connectedness.
For a nonempty independent set $I$, let $J=H-N_{H}[I]$.
Every independent set in $J$ can be enlarged by adding all of $I$.
Thus $\abs{J}\le c\alpha(J)\le c(\alpha(H)-\abs{I})$ by minimality.
Subtracting this bound from $\abs{H}>c\alpha(H)$ proves the lemma.
\end{proof}

Suppose now that Theorem~\ref{thm:main} fails for some $m\ge9$, and set $k=m-1$.
There is a $C_{k+1}$-free graph $G_0$ of order $k(n-1)+1$ with $\alpha(G_0)\le n-1\le k$.
Since $\abs{G_0}>k\alpha(G_0)$, Lemma~\ref{lem:expansion} gives an induced subgraph $G$ with $\alpha(G)\le k$ and
\begin{equation}\label{eq:expansion}
          \abs{N_G[I]}\ge k\abs{I}+1
          \qquad\text{for every nonempty independent set $I$ in $G$.}
\end{equation}
In particular, $\delta(G)\ge k$.
We keep this $C_{k+1}$-free graph $G$.

We use the following special case of Lemma~3.2 of Gao, Huo, and Ma~\cite{ghm}.\nopagebreak

\begin{lemma}\label{lem:paths}
Let $H$ be a connected nonbipartite graph with $\delta(H)\ge3$ and a cycle of length $L$.
For any partition of $V(H)$ into two nonempty sets and any integer $1\le r<L$, there is a path of length $r$ with ends in different parts.
\end{lemma}

In the next lemma, depth is distance from the root in the tree, even if shorter paths exist in $G$.
We use a path rotation as in P\'osa~\cite{posa} and close a path through two branches of the tree as in Verstra\"ete~\cite{ver}.

\begin{lemma}\label{lem:level}
Let $U$ be a nonempty set of vertices at the same depth $i$, where $1\le i\le\lfloor k/2\rfloor$, in a rooted tree $T$ contained in $G$.
Then
\[
            \abs{U}\le c\alpha(U),
            \qquad c=\max\{(k-1)/2,\omega(U)\}.
\]
\end{lemma}

\begin{figure}[ht]
\centering
\begin{tikzpicture}[x=1cm,y=1cm,thick,font=\small]
  \fill[blue!5] (-4.15,-.27) rectangle (4.15,.27);
  \node[anchor=west] at (4.25,0) {$U$};
  \draw (0,2.04)--(-2.85,0) (0,2.04)--(2.85,0);
  \foreach \x in {-1,1}{
    \draw[fill=white] (\x*.855,1.428) circle(3pt);
    \node[fill=white,inner sep=1pt,rotate=\x*-35.6] at (\x*1.65,.86) {$\cdots$};
    \node at (\x*2.13,1.35) {$\ell$ edges};
  }
  \draw[very thick,blue!60!black] (-2.85,0)--(2.85,0);
  \foreach \x in {-1.85,-1.1,1.1,1.85}
    \draw[draw=blue!60!black,fill=white] (\x,0) circle(3pt);
  \node[fill=blue!5,inner sep=1.4pt,text=blue!60!black] at (0,0) {$\cdots$};
  \draw[fill=white] (0,2.04) circle (3.5pt) node[above=2pt] {$v$};
  \draw[fill=white] (-2.85,0) circle (3.5pt) node[below=6pt] {$x$};
  \draw[fill=white] (2.85,0) circle (3.5pt) node[below=6pt] {$y$};
  \node[below=6pt,text=blue!60!black] at (0,0) {$k+1-2\ell$ edges};
\end{tikzpicture}
\caption{The tree path goes through $v$, while the blue path lies entirely in $U$.}
\label{fig:tree}
\end{figure}
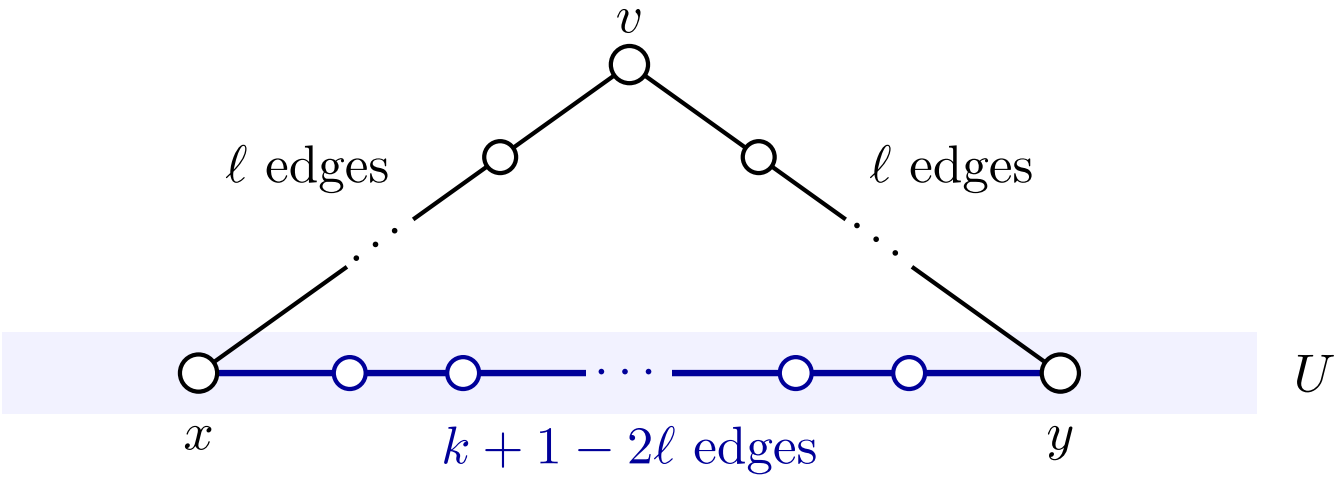

\begin{proof}
Suppose $\abs{U}>c\alpha(U)$ and apply Lemma~\ref{lem:expansion} to $G[U]$.
The resulting connected graph $H$ is nonbipartite, since $\abs{H}>c\alpha(H)>2\alpha(H)$ rules out a partition into two independent sets.
Applying Lemma~\ref{lem:expansion} to singletons gives $d=\delta(H)\ge\lfloor c\rfloor\ge3$.
Also $d\ge\omega(H)$, since $\omega(H)\le\omega(U)\le c$.
By the same lemma, the union of the closed neighborhoods of any two nonadjacent vertices of $H$ has size greater than $2c\ge k-1$.

We first show that $H$ has a cycle of length at least $k$.
Otherwise, let $v_1,\ldots,v_b$ be any longest path in $H$.
All neighbors of $v_1$ lie on the path, and each neighbor $v_j$ has $j<k$, since for $j\ge k$ the first $j$ vertices would form a cycle.
If $j\ge3$, the edge $v_1v_j$ gives another longest path
\[
                 v_{j-1},v_{j-2},\ldots,v_1,v_j,\ldots,v_b.
\]
The first $\min\{b,k-1\}$ vertices form the same set on both paths.
By the preceding observation about the first vertex of a longest path, this set contains both $N_{H}[v_1]$ and $N_{H}[v_{j-1}]$.
Their union has size at most $k-1$, so $v_1$ and $v_{j-1}$ must be adjacent.
Consequently the indices of the neighbors of $v_1$ have no gaps, and $v_1$ is adjacent to the next $d$ vertices.

This holds at the start of every longest path.
For $2\le h\le d$, use $v_1v_{h+1}$ to reverse the first $h$ vertices.
Now $v_h$ comes first, and the first $d+1$ vertices are unchanged as a set.
Thus each of $v_1,\ldots,v_{d}$ is adjacent to all the others among $v_1,\ldots,v_{d+1}$.
This gives a clique of order $d+1$, a contradiction.

Let $v$ be the deepest common ancestor of the vertices of $H$ in the tree, and let $\ell$ be their common distance from $v$.
At least two branches below $v$ meet $H$, since otherwise all vertices of $H$ would have a deeper common ancestor.
Partition $V(H)$ into the vertices in one such branch and the rest.
Since $1\le\ell\le\lfloor k/2\rfloor$, we have $1\le k+1-2\ell<k$.
By Lemma~\ref{lem:paths}, $H$ has a path of length $k+1-2\ell$ with ends $x$ and $y$ in different parts.
The tree path between them has length $2\ell$ and all its internal vertices lie above depth $i$.
The two paths therefore form a $C_{k+1}$, as in Figure~\ref{fig:tree}, a contradiction.
\end{proof}

\begin{lemma}\label{lem:clique}
The graph $G$ contains a clique of order greater than $k/2$.
\end{lemma}

\begin{proof}
Suppose $\omega(G)\le\lfloor k/2\rfloor$ and fix a vertex $v$. 
Every clique in $N_G(v)$ extends to a larger clique by adding $v$.
Apply Lemma~\ref{lem:level} to the leaves of the star with center $v$ and leaf set $N_G(v)$.
Since $\omega(N_G(v))\le\lfloor k/2\rfloor-1$, the lemma gives
\[
                 \alpha(N_G(v))\ge\frac{2\abs{N_G(v)}}{k-1}
                              \ge\frac{2k}{k-1}>2.
\]
Choose three independent neighbors of $v$ and let $D_1$ consist of these three vertices.

For $i\ge2$, let $D_i$ consist of the vertices at distance $i-1$ from $D_1$ in $G-v$.
Join each vertex of $D_i$ for $i\ge2$ to one neighbor in $D_{i-1}$, and join the three vertices of $D_1$ to $v$.
These edges form a tree rooted at $v$ in which $D_i$ lies at depth $i$, even if some vertices in later layers are also adjacent to $v$ in $G$.
By Lemma~\ref{lem:level} and $\omega(G)\le k/2$,
\[
    \abs{D_i}\le \tfrac{k}{2}\alpha(D_i)
    \qquad (2\le i\le\lfloor k/2\rfloor),
\]
which also holds for empty layers.

In $G-v$, distances from $D_1$ differ by at most one along any edge, so a vertex in $D_j$ has neighbors only in its own layer and the adjoining layers.
Thus taking a largest independent set in each of $D_i,D_{i-2},\ldots$ gives an independent set of size
\[
                   p_i=\alpha(D_i)+\alpha(D_{i-2})+\cdots,
\]
where we stop at $D_1$ or $D_2$.

We have $p_1=3$ and claim that $p_i\ge p_{i-1}+3$ for $2\le i\le\lfloor k/2\rfloor$.
Indeed, suppose inductively that $p_{i-1}>0$.
The closed neighborhood of the corresponding independent set lies in $\{v\}\cup D_1\cup\cdots\cup D_i$.
The sum $p_{i-1}+p_i$ includes $\alpha(D_j)$ once for each $1\le j\le i$, with $\alpha(D_1)=3$.
Thus~\eqref{eq:expansion} gives
\[
       kp_{i-1}+1 \le 1+3+\sum_{j=2}^i\abs{D_j}
             \le 4+\frac{k}{2}(p_{i-1}+p_i-3).
\]
Hence $p_i\ge p_{i-1}+3-6/k>p_{i-1}+2$, since $k\ge8$.
As $p_i$ is an integer, this proves the claim.
It follows that $\alpha(G)\ge p_{\lfloor k/2\rfloor}\ge3\lfloor k/2\rfloor>k$, a contradiction.
\end{proof}

\section{A cycle through a maximum clique}

Fix a maximum clique $Q$ in $G$ and put $t=\abs{Q}$.
By Lemma~\ref{lem:clique}, we have $t>k/2$.
Since $k\ge8$ and $G$ contains no $C_{k+1}$, it follows that
\begin{equation}\label{eq:range}
                    5\le t\le k\le 2t-1.
\end{equation}
Among all cycles of length at most $k$ containing every vertex of $Q$, choose a longest one $C$.
Such a cycle exists since $Q$ itself contains a cycle of length $t$.
Break ties by minimizing the number $e$ of components of $C-Q$.
Each component is a maximal path of consecutive vertices outside $Q$ along $C$, possibly a single vertex.
We consider only edges of the cycle.

The next lemma lets us shorten a longer cycle without losing any vertex of $Q$.

\begin{lemma}\label{lem:shorten}
Let $D$ be a cycle of length $k+\sigma$ containing all vertices of $Q$, where $1\le \sigma<t$.
A smallest component of $D-Q$ has at most $\sigma$ vertices.
By repeatedly bypassing a smallest component along a clique edge, we can obtain a cycle of length $k$ through all of $Q$.
\end{lemma}

\begin{proof}
Suppose each of the $b$ components of $D-Q$ has at least $\sigma+1$ vertices.
By~\eqref{eq:range},
\[
                b(\sigma+1)\le k+\sigma-t\le t-1+\sigma.
\]
At most $2b$ vertices of $Q$ have a neighbor outside $Q$ on $D$.
This leaves at least $\sigma-1$ vertices of $Q$ whose two neighbors on $D$ belong to $Q$.
Indeed, if $b=1$, then $t-2\ge \sigma-1$, and if $b\ge2$, the displayed inequality gives
\[
                  t-2b\ge(b-1)(\sigma-1)\ge \sigma-1.
\]
Omit $\sigma-1$ such vertices, joining the two neighbors of each omitted vertex by a clique edge.
We can do this one vertex at a time, since each remaining chosen vertex still has both neighbors in $Q$.
The resulting cycle has length $k+1$, a contradiction.

We can therefore bypass a smallest component by joining its two neighbors in $Q$ directly.
This retains all of $Q$, removes one component, and leaves at least $k$ vertices.
As long as the length exceeds $k$, the same argument applies with a smaller excess.
\end{proof}

Put $S=V(C)$ and $H=G-S$.
Orient $C$, denote the successor of $p$ by $p^+$, and put
\[
                        X=\{p^+:p\in Q\}.
\]
Thus $\abs{X}=t$.
We seek an independent set near $X$.
To see why the successors are useful, consider a path through $H$ between two of them.

\begin{lemma}\label{lem:splice}
Suppose $P$ is a path between distinct $x,y\in X$ with all its $d$ internal vertices in $H$, where $1\le d<t$.
Then $\abs{S}=k$, $x,y\in Q$, and $d\ge2$.
There is an $x$--$y$ path with vertex set $S$, and every component of $C-Q$ has at least $d$ vertices.
\end{lemma}

\begin{proof}
Write $x=p^+$ and $y=q^+$ with $p,q\in Q$.
Delete $px$ and $qy$ from $C$ and add $pq$.
This gives a path from $x$ along $C$ to $q$, across to $p$, and then backwards along $C$ to $y$.
It uses every vertex of $S$ exactly once, even if $x=q$ or $y=p$, when one of the two arcs is a single vertex.
Adding $P$ gives a cycle $C'$ of length $\abs{S}+d$ through all of $Q$ (Figure~\ref{fig:splice}).

\begin{figure}[ht]
\centering
\begin{tikzpicture}[x=1cm,y=1cm,thick,font=\small]
  \foreach \off in {0,7}{
    \begin{scope}[shift={(\off,0)}]
      \draw (0,0) .. controls (-1.02,.4) and (-1.02,1.34) .. (0,1.74);
      \draw (3.75,0) .. controls (4.77,.4) and (4.77,1.34) .. (3.75,1.74);
      \ifnum\off=0
        \draw[dashed,->,>=stealth,shorten >=5.5pt] (0,1.74)--(3.75,1.74);
        \draw[dashed,->,>=stealth,shorten >=5.5pt] (3.75,0)--(0,0);
        \node at (1.875,.87) {$C$};
        \node[above=4pt] at (3.75,1.74) {$x$};
        \node[below=4pt] at (3.75,0) {$q$};
      \else
        \draw[blue!60!black,very thick] (0,1.74)--(3.75,1.74);
        \draw[blue!60!black,very thick] (0,0)--(3.75,0);
        \foreach \xx in {0.72,1.25,3.03}{
          \draw[draw=blue!60!black,fill=white] (\xx,0) circle (3pt);
        }
        \node[fill=white,inner sep=1pt,text=blue!60!black] at (2.12,0) {$\cdots$};
        \node at (1.875,.87) {$C'$};
        \node[above=4pt] at (3.75,1.74) {$q$};
        \node[below=4pt] at (3.75,0) {$x$};
        \node[below=4pt,text=blue!60!black] at (1.875,0) {$P$};
      \fi
      \node[above=4pt] at (0,1.74) {$p$};
      \node[below=4pt] at (0,0) {$y$};
      \foreach \xx in {0,3.75}{
        \foreach \yy in {0,1.74}{
          \draw[fill=white] (\xx,\yy) circle (3.5pt);
        }
      }
    \end{scope}
  }
  \draw[->] (4.86,.87)--(5.89,.87);
\end{tikzpicture}
\caption{Delete the dashed edges and reconnect the two arcs by the edge $pq$ and the path $P$.}
\label{fig:splice}
\end{figure}
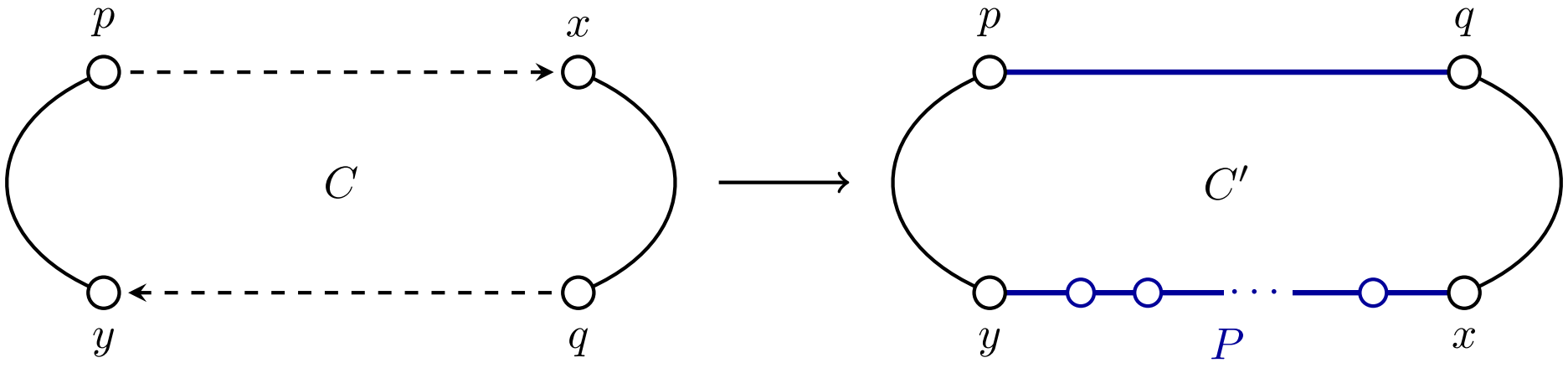

By maximality of $\abs{S}$, the length of $C'$ exceeds $k$.
Its excess is at most $d<t$, so Lemma~\ref{lem:shorten} gives a cycle of length $k$ through $Q$.
It follows that $\abs{S}=k$, and $d=1$ is impossible since $C'$ would have length $k+1$.

Let $a=\abs{\{x,y\}\setminus Q}$.
Each component outside $Q$ accounts for two cycle edges between $Q$ and its complement.
We deleted $a$ such edges and added $2-a$, one for each end of $P$ in $Q$.
Thus $C'-Q$ has $(2e-a+2-a)/2=e+1-a$ components.
If the shortening took $h$ steps, the resulting cycle has $e+1-a-h$ components outside $Q$.
By minimality of $e$,
\[
                         e\le e+1-a-h.
\]
Since $h\ge1$, we have $a=0$ and $h=1$.
Thus $x,y\in Q$, and every component of $C-Q$ remains intact on $C'$.
The single step reduced the length from $k+d$ to $k$ by removing a smallest component.
Hence every component of $C-Q$ has at least $d$ vertices.
\end{proof}

\begin{lemma}\label{lem:two}
If a path as in Lemma~\ref{lem:splice} exists with $d=2$, then all such paths with $d=2$ have a common end $z\in X\cap Q$, and no such path exists with $d=3$.
\end{lemma}

\begin{proof}
Let $Z$ consist of the vertices of $Q$ whose two neighbors on $C$ belong to $Q$.
Then $Z\subseteq X\cap Q$.
By Lemma~\ref{lem:splice} with $d=2$, we have $2e\le k-t\le t-1$.
At most $2e$ vertices of $Q$ have a neighbor outside $Q$ on $C$, so $\abs{Z}\ge t-2e\ge1$.

For any such path with $d=2$ and ends $x,y$, the cycle $C'$ in the proof of Lemma~\ref{lem:splice} has length $k+2$.
The only vertices of $Q$ that can acquire a neighbor outside $Q$ on $C'$ are $x$ and $y$.
Thus any vertex in $Z\setminus\{x,y\}$ still has both neighbors in $Q$ on $C'$.
Bypassing that vertex would give a $C_{k+1}$.
Thus $Z\subseteq\{x,y\}$ for every such path, and any $z\in Z$ is a common end.

In particular, $t-2e\le\abs{Z}\le2$, so $t-2\le2e$.
A path with $d=3$ would give $3e\le k-t\le t-1$ by Lemma~\ref{lem:splice}.
Together these inequalities imply $3(t-2)\le2(t-1)$, contrary to $t\ge5$.
\end{proof}

\section{Finding the independent set}

For each $x\in X$, put
\[
               A_x=N_G(x)\cap V(H),\qquad B_x=N_H[A_x].
\]
Each $A_x$ is nonempty since $\delta(G)\ge k\ge\abs{S}$.
The sets $A_x$ are pairwise disjoint, since a common vertex would give a path with $d=1$ in Lemma~\ref{lem:splice}.
Thus $u\in A_x$ has no neighbor in $X\setminus\{x\}$, so at most $\abs{S}-t+1$ of its neighbors lie in $S$.
It follows that
\begin{equation}\label{eq:size}
            \abs{B_x}\ge\abs{N_H[u]}\ge k+1-(\abs{S}-t+1)\ge t.
\end{equation}

We would like to choose two nonadjacent vertices from each $A_x$.
If $A_x$ is a clique, we can safely look farther away.

\begin{lemma}\label{lem:separation}
Let $x,y\in X$ be distinct.
If $A_x$ is a clique, then $B_x$ and $B_y$ are disjoint and no edge joins them.
\end{lemma}

\begin{proof}
Suppose $B_x$ and $B_y$ meet or an edge joins them.
Every vertex of $B_x$ is at distance at most one from $A_x$ in $H$, and similarly for $B_y$ and $A_y$.
Allowing one more edge between the neighborhoods, we obtain a path in $H$ from $A_x$ to $A_y$ of length at most three.
Take a shortest such path and extend it at its ends by $x$ and $y$.
Since $A_x$ and $A_y$ are disjoint, the resulting path has $d$ internal vertices with $2\le d\le4<t$.

By Lemma~\ref{lem:splice}, $x,y\in Q$ and there is also a path $x=v_0,v_1,\ldots,v_{k-1}=y$ with vertex set $S$.
Only the first internal vertex of the path through $H$ belongs to $A_x$, by minimality of the path from $A_x$ to $A_y$.
As $A_x$ is a clique, we can insert any number of its other vertices between $x$ and this first vertex.
In this way we obtain an $x$--$y$ path through $H$ with exactly $h$ internal vertices for every $h$ from $d$ to $d+\abs{A_x}-1$.
All these integers are less than $k-1$, since $d\le4<k-1$ and a path with $k-1$ internal vertices would close with $xy$ to form a $C_{k+1}$.

For each such $h$, the edge $xv_h$ is absent.
Otherwise $x,v_h,v_{h+1},\ldots,v_{k-1}$ would be a path of length $k-h$ in $S$, and the path through $H$ has length $h+1$.
Together they would form a $C_{k+1}$.
Thus $x$ misses at least $\abs{A_x}$ vertices of $S\setminus\{x\}$ and has exactly $\abs{A_x}$ neighbors outside $S$.
Its degree is at most $k-1$, a contradiction.
\end{proof}

\begin{proof}[Completion of the proof of Theorem~\ref{thm:main}]
An edge between $A_x$ and $A_y$ for distinct $x,y$ gives a path as in Lemma~\ref{lem:two} with two internal vertices.
Hence we can fix $z\in X\cap Q$ such that every edge between distinct sets $A_x$ has an end in $A_z$.
If there is no such edge, take any $z\in X\cap Q$, which is nonempty since $2t>\abs{S}$.

For each $x\in X\setminus\{z\}$, choose a set $I_x$ as follows.
If $A_x$ is not a clique, choose two nonadjacent vertices in $A_x$.
Otherwise, if $B_x$ is not a clique, choose two nonadjacent vertices in $B_x$.
If $B_x$ is a clique, choose one vertex in $A_x$.
These sets are disjoint and their union is independent.
Indeed, the sets $A_x$ for $x\ne z$ are disjoint with no edges between them.
Whenever $I_x$ is not contained in $A_x$, the set $A_x$ is a clique, so Lemma~\ref{lem:separation} separates $B_x$ from every other $B_y$.
In particular, all our choices avoid $A_z$, so none is adjacent to $z$.

\emph{Choosing a pair at $z$.}
Suppose first that no edge joins distinct sets $A_x$.
The same argument lets us add two nonadjacent vertices of $A_z$ if they exist.
If $A_z$ is a clique, then $\abs{B_z\cup\{z\}}>t=\omega(G)$ by~\eqref{eq:size}.
We can add a nonadjacent pair from this set by Lemma~\ref{lem:separation} and our observation about $z$.

Now suppose there is an edge $u_zu_y$ with $u_z\in A_z$ and $u_y\in A_y$, where $y\ne z$.
No vertex of $H$ has neighbors in two distinct sets $A_x$.
Such a vertex and its two neighbors would give the three internal vertices of a path forbidden by Lemma~\ref{lem:two}.
Choose $w\in N_H(u_z)\setminus I_y$, which is possible since $\abs{N_H(u_z)}\ge t-1>2$ by~\eqref{eq:size}.
We take $z$ and $w$ as our pair.

Since $u_z$ has a neighbor $u_y$ in $A_y$, its neighbor $w$ belongs to no $A_x$ other than possibly $A_y$.
Thus $w$ is nonadjacent to $z$, and we chose $w$ outside $I_y$.
Also, $w$ has a neighbor $u_z$ in $A_z$, so $w$ has no neighbor in any other $A_x$.
If $I_x$ is not contained in $A_x$, Lemma~\ref{lem:separation} separates $I_x$ from $B_z$, which contains $w$.
Thus we can add the pair $\{z,w\}$.

\emph{Counting the vertices.}
Denote the pair at $z$ by $I_z$ and let $Y=\{x\in X:\abs{I_x}=1\}$.
If $Y$ is empty, we have $2t\ge k+1$ independent vertices.
Otherwise, fix any $x\in Y$ and $u\in A_x$.
Since $B_x$ is a clique, $\abs{B_x}\le t$, so equality holds throughout~\eqref{eq:size}.
Thus $\abs{S}=k$ and $u$ has exactly $\abs{S}-t+1$ neighbors in $S$.
These are all the vertices of $S$ except those in $X\setminus\{x\}$.

For each $p_{\mathrm{out}}\in S\setminus Q$, we have $p_{\mathrm{out}}^+\notin X$ since its predecessor is $p_{\mathrm{out}}$.
Thus $u$ is adjacent to $p_{\mathrm{out}}^+$ and must miss $p_{\mathrm{out}}$, since otherwise inserting $u$ between $p_{\mathrm{out}}$ and $p_{\mathrm{out}}^+$ would give a $C_{k+1}$.
Hence $S\setminus Q\subseteq X\setminus\{x\}$ for every $x\in Y$.
It follows that $X\setminus Y$ contains all $k-t$ vertices of $S\setminus Q$ as well as $z\in Q$.
At least $k-t+1$ choices are pairs, so we have at least $t+(k-t+1)=k+1$ independent vertices.
In either case we contradict $\alpha(G)\le k$.
\end{proof}

\medskip

\noindent\textbf{Acknowledgments.}
This research was supported by the National Key Research and Development Program of China (Grant No.~2024YFA1013900), the National Natural Science Foundation of China (Grant Nos.~12471327, 12571368, and 12671403), and the Natural Science Foundation of Hebei Province (Grant No.~A2026205045).

\medskip

\noindent\textbf{AI statement.}
The authors used AI tools to discuss proof strategies, check proofs, and improve the exposition. They take full responsibility for the content and correctness of this paper.

\end{document}